\documentclass{amsart}
\usepackage{chngcntr}
\usepackage{apptools}
\usepackage{color}
\usepackage{amsthm,amssymb,verbatim}
\usepackage{graphicx}
\usepackage{enumerate}
\usepackage[normalem]{ulem}
\DeclareMathSymbol{\mh}{\mathord}{operators}{`\-}

\newcommand{\tGg}{\widetilde{\Gg}}
\newcommand{\tN}{\widetilde{N}}

\newcommand{\Ff}{\mathcal F}

 \newcommand{\Cc}{\mathcal C}
 \newcommand{\Dd}{\mathcal{D}}

 \newcommand{\Ee}{\mathcal{E}}
 \newcommand{\Gg}{\mathcal{G}}

 \newcommand{\Mm}{\mathcal{M}}

\newcommand{\Pp}{\mathcal{P}}

  \newcommand{\Ss}{\mathcal{S}}
 \newcommand{\Bb}{\mathcal B}
 \newcommand{\RR}{\mathbf{R}}  % reals
 \newcommand{\R}{\mathbb{R}}
 
 \newcommand{\tGbump}{\tGg_{\textnormal{bumpy}}}

 \newcommand{\reach}{\operatorname{reach}}
 
 \newcommand{\Tt}{\mathcal{T}}

  \newcommand{\tG}{\widetilde{G}}

    \newcommand{\dist}{\operatorname{dist}}

 \newcommand{\eps}{\epsilon}
 \newcommand{\Tan}{\operatorname{Tan}}
 
 \newcommand{\Kk}{\mathcal{K}}

 \newcommand{\Nn}{\mathbb{N}}

\newcommand{\Index}{\operatorname{index}}

\usepackage{amsthm}

\input epsf
\def\begfig {
\begin{figure}
\small }
\def\endfig {
\normalsize
\end{figure}
}

\newcommand{\Zz}{\mathbb{Z}}

    \newtheorem{theorem}    {Theorem}      [section]
    \newtheorem{lemma}      [theorem]       {Lemma}
    \newtheorem{corollary}  [theorem]     {Corollary}
    \newtheorem{proposition}       [theorem]       {Proposition}

\newtheorem{claim}{Claim}[theorem]

    \newtheorem*{theorem*}{Theorem}
    \newtheorem*{definition*}{Definition}
     \newtheorem*{remark*}{Remark}
     \newtheorem*{claim*}{Claim}

    \theoremstyle{definition}
    \newtheorem{definition}  [theorem] {Definition}
     
    \theoremstyle{definition}
    \newtheorem{remark}   [theorem]       {Remark}

\usepackage{enumerate}
\usepackage{hyperref}
\usepackage[alphabetic, msc-links, backrefs]{amsrefs}
\title{Degree Theory for Minimal Submanifolds}
\author{Brian White}
\address{Brian White\newline
Department of Mathematics \newline
 Stanford University \newline 
  Stanford, CA 94305, USA\newline
{\sl E-mail address:} {\bf bcwhite@stanford.edu}
}
\date{December 9, 2026}

\begin{document}
\begin{abstract}
We define an integer degree for compact, relatively open families of
embedded minimal submanifolds with prescribed boundary. When every
member of the family is nondegenerate, the degree is the number of surfaces of even index minus the number of surfaces of odd index. The degree is invariant along good paths on
which both the metric and the boundary may vary. We also give an
equivariant version for finite group actions.
\end{abstract}
\maketitle
\tableofcontents

\section{Introduction}
Suppose that $g$ is a smooth Riemannian metric on a manifold $N$,  that $1\le m < \dim N$, and that $\Gamma$ is a smooth, 
compact $(m-1)$-dimensional submanifold 
of $N$ without boundary. Let $K$ be a set of  compact,  smoothly embedded, $m$-dimensional, $g$-minimal manifolds $M$
 such that $\partial M= \Gamma$.
Can one meaningfully assign an integer invariant
to $(g,\Gamma,K)$ that, in some sense, counts the number of surfaces in $K$?
The number should not change under well-behaved deformations of $g$, $\Gamma$, and $K$.

This paper shows how to assign such an invariant for a rather general class of $g$, $\Gamma$, and $K$.
In particular, we assign an integer invariant $\deg(g,\Gamma,K)$ if
\begin{enumerate}
\item $K$ is compact with respect to smooth, multiplicity-one convergence.
\item $K$ has the following openness property: if $M_i$ are compact, $m$-dimensional, smoothly embedded, $g$-minimal surfaces with boundary $\Gamma$ and if the $M_i$ converge smoothly with multiplicity one to a limit $M\in K$, then $M_i\in K$ for all sufficiently large~$i$.
\end{enumerate}
Let $\Tt$ be the space of all such triples $(g,\Gamma,K)$.

\begin{theorem}
\label{intro-theorem-1}
There is a unique map
\[
  \deg: \Tt\to \Zz
\]
such that
\begin{enumerate}
\item If $(g,\Gamma,K)\in \Tt$
and if each surface in $K$ has nullity $0$, then
\[
  \deg(g,\Gamma,K)
  =
  \sum_{M\in K}(-1)^{\Index(M,g)}.
\]
\item If $t\in[0,1]\mapsto (g(t),\Gamma(t),K(t))$ is a
good 
 path (see Definition~\ref{good-path-definition}) in $\Tt$, then $\deg(g(t),\Gamma(t),K(t))$ is independent of~$t$.
\end{enumerate}
\end{theorem}

As a consequence of 
Theorem~\ref{intro-theorem-1}, we prove

\begin{theorem}
\label{intro-theorem-2}
Let $\Sigma$ be a smooth, 
compact $m$-dimensional manifold, each component of which has nonempty boundary.
Suppose $g$ is a smooth Riemannian metric on $N$.
Let $\Ff_g$ be the set of all pairs $(C,K)$ such that:
\begin{enumerate}
\item $C$ is a nonempty path-connected set of smooth submanifolds of $N$ that are diffeomorphic to $\partial\Sigma$.
\item $K$ is a set of smoothly embedded, $g$-minimal surfaces $M$ such that $M$ is  diffeomorphic to~$\Sigma$
and $\partial M\in C$.
\item The map
\[
    M\in K \mapsto \partial M\in C
\]
is proper.
\item $K$ has the following openness property.  If $(M_i)$ is a sequence of smoothly embedded, $g$-minimal surfaces
diffeomorphic to $\Sigma$ and with $\partial M_i\in C$, and
if $M_i$ converges smoothly with multiplicity one to some $M\in K$, then $M_i\in K$ for all sufficiently large~$i$.
\end{enumerate}
For $(C,K)\in \Ff_g$ and $\Gamma\in C$, let 
 $K(\Gamma)=\{M\in K: \partial M=\Gamma\}$.
There is a unique map
$
  \deg_g: \Ff_g \to \Zz
$
satisfying both of the following conditions
 for every $(C,K)\in \Ff_g$ and every $\Gamma$ in $C$:
\begin{enumerate}[\upshape(i)]
\item 
$\deg_g(C,K)
  =
\deg_g(\{\Gamma\}, K(\Gamma))$.
\item 
If each surface in $K(\Gamma)$ has nullity~$0$, then
\[
 \deg_g(C,K)
 =
 \sum_{M\in K(\Gamma)}
 (-1)^{\Index(M,g)}.
\]
\end{enumerate}
\end{theorem}

Now suppose $G$ is a finite
group of smooth diffeomorphisms of $N$.
Theorems~\ref{intro-theorem-1} and~\ref{intro-theorem-2} remain true
if one restricts to $G$-invariant metrics, boundaries, and surfaces, provided one replaces ``nullity'' and ``index'' by ``$G$-nullity'' and ``$G$-index''.
(The $G$-nullity of a compact minimal surface is the dimension of the space of $G$-equivariant normal Jacobi fields that vanish on the boundary, and the $G$-index is the sum of the multiplicities
of the negative eigenvalues of the Jacobi operator on $G$-equivariant normal vector fields that vanish on the boundary.)

The degree theory is based on the degree theories in~\cite{white-space-1} and~\cite{white-space-2}.
The author believes that the version in this paper is easier to use and more flexible than the versions in those papers.
In~\cite{hmw-expanders}, the new version 
is used extensively in constructing
counterexamples to Ilmanen's genus-reduction conjecture.
See~\cite{white-torus}, \cite{white-new},
\cite{hoffman-white-number},
and~\cite{htw} for other applications of degree theory to minimal surfaces.
In~\cite{bw3}, Bernstein and Wang develop a degree theory for a class of  asymptotically conical expanders for mean curvature flow.

The use of mapping degrees in minimal surface theory was pioneered by Tomi and Tromba~\cite{tomi-tromba-disk}. 
See also~\cite{tomi-tromba-index},
\cite{tromba-degree}, and
\cite{tromba-open}.

I would like to thank David Hoffman and Francisco Mart\'in for many helpful suggestions.
ChatGPT and Gemini were useful in locating references.  Also, I had ChatGPT proofread several versions.  ChatGPT made many suggestions, most of which I adopted.  I did not ask it to find proofs, but occasionally it provided an alternate proof without being asked.  See Remark~\ref{AI-remark}.

\section{Preliminaries}
\label{prelim-section}

\newcommand{\Nfree}{N_{\rm free}}

We let $N$ be a smooth $n$-manifold, and $G$ be a finite
group of diffeomorphisms of $N$.
The manifold $N$ need not be connected, but we assume that it has only finitely many connected components.
Without loss of generality, we can assume (by~\cite{z-wang}*{Proposition~1.2}) that $N$ is a properly embedded submanifold of some Euclidean space $E$, and that $G$ is a subgroup of the special orthogonal group on $E$. (Proposition~1.2 of~\cite{z-wang} is stated for compact manifolds $N$, but the same proof works for arbitrary $N$.)
By replacing $E$ by a larger Euclidean space,
we can assume  that
\[
  \dim N < \dim E.
\]

We 
 let $\Gg$ be the space of
all smooth, $G$-invariant Riemannian metrics $g$ on $N$.

A $G$-manifold is a smooth manifold $M$ together with an action of $G$ on $M$, i.e., a homomorphism of $G$
to the diffeomorphism group of $M$.
We let $\Sigma$ be a compact,  $m$-dimensional $G$-manifold-with-boundary. 
(The boundary may be empty.)

If $\Sigma$ has nonempty boundary, we let $\Bb$ be the space of all smooth (i.e., $C^\infty)$ embedded submanifolds $\Gamma$ of $N$ 
such that
\begin{enumerate}
\item $\Gamma$ is diffeomorphic to $\partial \Sigma$.
\item $\Gamma$ is invariant under $G$. (Each element of $G$ maps $\Gamma$ to itself.)
\end{enumerate}
  We let $d_\Bb$ be a metric on $\Bb$ such that $(\Bb,d_\Bb)$ is a separable metric space and such that
\[
   d_\Bb(\Gamma_i,\Gamma)\to 0
\]
if and only if $\Gamma_i$ converges smoothly with multiplicity $1$ to $\Gamma$.
If $\partial\Sigma=\varnothing$,
we let $\Bb=\{\varnothing\}$
and we let $d_\Bb(\varnothing, \varnothing)=0$.

If $M$ is a closed subset of $E$,
we define $\reach(M)$ to be the supremum of numbers $s$ with the following property: if 
\[
  \dist (p,M)<s,
\]
then there is a unique point  $q\in M$ nearest to $p$.
Note that if $M$ is a $C^2$ submanifold of $E$ (possibly with nonempty boundary) and if $\reach(M)>0$, then the principal curvatures of $M$ are bounded  
in absolute value by $\reach(M)^{-1}$.
Note that if closed sets $S_i$ converge as sets to a limit set $S$,
then
\[
  \reach(S)\ge \limsup_i \reach(S_i).
\]
(For nonempty closed sets $S_i$ and $S$ in $E$, we say that the $S_i$ converge as sets to $S$ provided $\dist(\cdot,S_i)$ converges pointwise to $\dist(\cdot,S)$.)

\begin{lemma}
\label{reach-lemma}
Suppose $M$ is a compact, $C^2$ submanifold-with-boundary of $E$.
Then one or more of the following hold:
\begin{enumerate}
\item 
there exist points $q\in E$ and $p_1\ne p_2$ in $M$ such that
\[
   |q-p_1|=|q-p_2| = \dist(q,M)=\reach(M),
\] 
\item
there is a point $p\in M$ and a unit vector $v$ in $\Tan(M,p)$ such that $|A_M(v,v)|= \reach(M)^{-1}$, where $A_M$ is the second fundamental form,
\item there is a point $q\in E\setminus M$ such that the point $p\in M$ closest to $q$ is in $\partial M$, and such that one of the principal curvatures of $\partial M$ at $p$ with respect to $\nu=(q-p)/|q-p|$ is equal to $\reach(M)^{-1}$.
\end{enumerate}
\end{lemma}

\begin{corollary}
\label{reach-corollary}
Suppose that $M_i$ ($i\in \Nn$) and $M$ are compact $C^2$ embedded submanifolds with boundary in a compact subset of $E$ and that the $M_i$ converge in $C^2$ to $M$ with multiplicity~$1$.
Then $\reach(M_i)$ converges to $\reach(M)$.
\end{corollary}

The proofs of Lemma~\ref{reach-lemma} and Corollary~\ref{reach-corollary} are straightforward.

\begin{theorem}[Compactness Theorem]
\label{compactness-theorem}
Suppose $k$ is an integer $\ge 2$ and $0< \alpha< 1$.
Suppose $q$ is an integer $\ge k$
or $q=\infty$.
Suppose $g_i$ is a sequence of $G$-invariant $C^q$ metrics on $N$ 
that converge in $C^q$ on compact subsets of $N$ to a metric $g$.
For each $i$, suppose $M_i$ is a compact, $G$-invariant  $g_i$-minimal submanifold of $N$ such that 
\begin{enumerate}
\item The $M_i$ lie in a compact subset $C$ of $N$.
\item Each $\partial M_i$ is a $C^{k,\alpha}$ embedded submanifold of $N$, and the $\partial M_i$ converge in $C^{k,\alpha}$ with multiplicity~$1$ to an
embedded manifold $\Gamma$.
\item $c:=\inf_i\reach(M_i)>0$.
\end{enumerate}
Then, after passing to a subsequence, the $M_i$ converge
in $C^{k,\alpha}$ with multiplicity~$1$ to a $g$-minimal submanifold $M$ with boundary~$\Gamma$, and $\reach(M_i)$ converges to $\reach(M)$.
\end{theorem}

\begin{proof}
By passing to a subsequence, we can assume that $M_i$ converge as sets to a compact subset $M$ of $C$.
The lower bound on reach implies
the principal curvatures of $M_i$ are bounded by $c^{-1}$.
Thus (for every $\beta\in (0,1)$), $M$ is a $C^{1,\beta}$ submanifold and the convergence is in $C^{1,\beta}$.  The lower bound on reach also implies that the limit is embedded and that the convergence is with multiplicity~$1$. By Schauder estimates, $M_i$ converges to $M$  in $C^{k,\beta}$. 
In particular, this holds for $\beta=\alpha$.
Since $M_i$ converges to $M$ in $C^{k,\alpha}$
and therefore in~$C^2$,  $\reach(M_i)$ converges to $\reach(M)$ by Corollary~\ref{reach-corollary}.
\end{proof}

\section{H\"older Spaces}
\label{holder-section}
Now suppose that $G$ is a finite group of linear isometries of the 
Euclidean space $E$ and that
 $N\subset E$ is a smooth, properly embedded, $G$-invariant submanifold.  (It could be all of $E$.)  We assume that $N$ is endowed with a smooth, $G$-invariant Riemannian metric.
If $M$ is a compact $G$-manifold,
we let
\[
  C^{k,\alpha}_G(M,N)
\]
be the set of $G$-equivariant, $C^{k,\alpha}$ maps of $M$ to $N$.
We define $C^k_G(M,N)$ and $C^\infty_G(M,N)$ in the analogous way.
We let $c^{k,\alpha}_G(M,N)$ 
be the closure of $C^\infty_G(M,N)$
with respect to the $C^{k,\alpha}$ norm.
If $0<\alpha<\beta<1$, then $C^{k,\beta}_G(M,N)$ is a dense subset 
of $c^{k,\alpha}_G(M,N)$.
The space $c^{k,\alpha}_G(M,N)$ is separable, whereas $C^{k,\alpha}_G(M,N)$ is, in general, not separable.

\section{Metric Space Theorems}

\begin{theorem}
\label{metric-space-theorem}
Suppose $X$ and $Y$ are  metric spaces and 
\[
  \pi: X \to Y
\]
is a Lipschitz map.
Suppose also that
\begin{equation}
\label{metric-hypothesis}
\begin{minipage}{0.9\linewidth}
\begin{quote}
If $K\subset X$ is closed and bounded, then
$
  \pi: K \to Y
$
is proper.
\end{quote}
\end{minipage}
\end{equation}
Let $\Pp$ be the set of pairs $(S,K)$ such that $S\subset Y$, $K$ is a relatively open subset of $\pi^{-1}(S)$, and 
\[
   \pi:K\to S
\]
is proper.

If $(S,K)\in \Pp$ and  
if $S$ is compact, 
 then
there exist an open set $U\subset Y$ and a bounded open set $W\subset X$ such that 
\begin{gather*}
    S\subset U, \\
   (U,W)\in \Pp,
\end{gather*}
and
\[
    K = W\cap \pi^{-1}(S) = \overline{W}\cap \pi^{-1}(S).
\]
If $\eps>0$, we can choose $(U,W)$
so that $W$ lies in an $\eps$-neighborhood of $K$, and 
if $S$ is path-connected and $Y$ is locally path-connected, then we can choose $(U,W)$ so that $U$ is path-connected.
\end{theorem}

\begin{proof}
Let $K'=\pi^{-1}(S)\setminus K$.
Since $\pi^{-1}(S)$ is a closed subset of $X$ and since $K$ is 
relatively open in $\pi^{-1}(S)$, it follows that $K'$ is a closed subset of $X$.
Since $\pi\vert_K$ is proper and since $S$ is compact, $K$ is compact.  

If $K=\varnothing$, let $W=\varnothing$ and let $U$ be any bounded open neighborhood of
$S$, taking the component containing $S$ in the path-connected case. 
Thus we may assume that $K$ is nonempty.
If $K'=\emptyset$, let $\delta=\infty$.
Otherwise, since $K$ is compact and $K'$ is closed,  $\dist(\cdot,K')$ achieves a positive minimum on $K$, and we let $\delta$ be that minimum: 
\[
 \delta:=\min_{p\in K}\dist(p,K')>0.
\]
Choose $a$ so that
\[
   0 < a < \min\{\eps, \,\delta/2\}.
\]
Let
\begin{align*}
&f: X \to \RR, \\
&f(p)=\dist(p,K).
\end{align*}

Since $f^{-1}[0,a]$ is closed and bounded,
\[
  \pi: f^{-1}[0,a]\to Y
\]
is proper.  Let
\[
  C = f^{-1}(a).
\]
Then $C$ is a closed bounded subset of $X$, so $\pi:C\to Y$ is proper, so  $\pi(C)$ is a closed subset of $Y$.
Consequently,
\[
U:= Y\setminus\pi(C)
\]
is an open subset of $Y$.

Now
\begin{align*}
\pi^{-1}(S)
&= K\cup K'  \\
&\subset f^{-1}(0) \cup f^{-1}([2a,\infty))
\\
&\subset \{f\ne a\} \\
&= X\setminus C.
\end{align*}
Thus $S$ is disjoint from $\pi(C)$, so
\[
  S\subset U.
\]

Let
\[
W:= \pi^{-1}(U) \cap f^{-1}[0,a].
\]
Since $\pi:f^{-1}[0,a]\to Y$
is proper, $\pi:W\to U$
is also proper.

Now
\begin{align*}
W
&= \pi^{-1}(U) \cap \{f\le a\}
\\
&= (\pi^{-1}(U)\cap\{f<a\})
\cup
(\pi^{-1}(U)\cap \{f=a\})
\\
&=
(\pi^{-1}(U)\cap\{f<a\})
\cup
(\pi^{-1}(U)\cap C)
\\
&=
\pi^{-1}(U)\cap \{f<a\}.
\end{align*}
Thus $W$ is the intersection of two open sets, so it is open.

Since $\overline{W}\subset \{f\le a\}$ and since
$f \ge 2a$ on $K'$, we have 
$\overline{W}\cap \pi^{-1}(S)=K$.

We have proved the existence of $U$ and $W$.  
To prove the last assertion
about path-connectedness, 
let $U^*$ be the connected component of $U$ containing $S$
and let $W^*=W\cap \pi^{-1}(U^*)$.
Then $(U^*,W^*)$ has the asserted properties.
\end{proof}

\begin{theorem}
\label{disjoint-metric-space-theorem}
Suppose in Theorem~\ref{metric-space-theorem} that 
$(S,K_i)\in \Pp$ for $i=1,2$, that $S$ is compact, and that $K_1$ and $K_2$ are disjoint
and nonempty.  Then 
there exist an  open set $U\subset Y$ and disjoint bounded open sets $W_1,W_2\subset X$ such that
\begin{gather*}
S\subset U, \\
(U,W_i)\in \Pp, \; \; \text{and} \; \;
K_i = W_i\cap \pi^{-1}(S) \; \, \text{for $i=1,2$.}
\end{gather*}
If $S$ is connected and if $Y$ is locally path-connected, we can choose $U$, $W_1$, and $W_2$ so that $U$ is path-connected.
\end{theorem}

\begin{proof}
Let 
\[
  \eps
  = 
  \min_{p_1\in K_1, \,p_2\in K_2}
  \dist(p_1,p_2).
\]
Because $K_1$ and $K_2$ are disjoint compact sets, the minimum is attained and is $>0$.
By Theorem~\ref{metric-space-theorem}, for $i=1,2$, there exist open sets $U_i\subset Y$
and bounded open sets $W_i\subset X$ such that, for each $i$, 
\begin{gather*}
(U_i,W_i)\in \Pp, \\
 S\subset U_i, \\
 K_i = W_i\cap \pi^{-1}(S), \\
W_i\subset\{p\in X: \dist(p,K_i)< \eps/2\}.
\end{gather*}
By the choice of $\eps$
and the triangle inequality, $W_1$ and $W_2$ are disjoint.

Now let $U=U_1\cap U_2$ and 
$W_i'=W_i\cap\pi^{-1}(U)$.
Then $U$, $W_1'$, and $W_2'$ have the asserted properties.
If $S$ is connected and $Y$ is locally path-connected, let $U$ be the connected component of $U_1\cap U_2$ containing $S$
and let $W_i'=W_i\cap \pi^{-1}(U)$.
\end{proof}

\section{Fixed Boundaries}
\label{fixed-b-section}

Throughout this section, 
\begin{enumerate}
\item
$\tN$ is a smooth, compact manifold-with-boundary. The boundary may be empty.
\item
$G$ is a finite group of smooth diffeomorphisms of $\tN$.
\item $\Gamma$ is a compact, $G$-invariant, $C^{q+1}$-embedded,  $(m-1)$-dimensional
manifold without boundary in $\tN\setminus\partial \tN$.  We allow $\Gamma$ to be empty.
\item $\tGg$ is the space of all $G$-invariant, $C^q$ Riemannian metrics on $\tN$, where $q$ is an integer $\ge 4$.
\item $\Mm_\Gamma$ is the space of all pairs $(M,g)$, where $g\in \tGg$ and $M$ is a nonempty
$G$-invariant, compact, $m$-dimensional, $g$-minimal submanifold of $\tN\setminus \partial \tN$ with 
 $\partial M=\Gamma$.
\end{enumerate}

As in 
Section~\ref{prelim-section}, we may, without loss of generality, assume that $\tN$ is a smooth submanifold of a Euclidean space $E$ and that $G$ is a finite group of isometries of $E$.
If $f$ is a function on $\tN$, we let $\|f\|_k$ be its $C^k$ norm with respect to the metric on $\tN$ induced by the Euclidean metric.

If $C$ is a compact subset of $\tN\setminus\partial \tN$, we define
\begin{equation}
\label{delta}
   \delta(C)=\left(\inf_{p\in C}\dist(p,\partial \tN)\right)^{-1}.
   \tag{*}
\end{equation}
If $C$ and $\partial\tN$ are both nonempty, then the infimum 
 in~\eqref{delta} is attained and is therefore $>0$, so (in that case) $\delta(C)<\infty$.
If either $C$ or $\partial\tN$ is empty, then the infimum 
 in~\eqref{delta}
is $+\infty$, so 
$\delta(C)=0$.

We define a metric $d(\cdot,\cdot)$
on $\Mm_\Gamma$ as follows:
\begin{align*}
d((M_1,g_1),(M_2,g_2))
&=
\|g_1-g_2\|_q
+
HD(M_1,M_2)
\\
&\qquad
+
|\reach(M_1)^{-1}-\reach(M_2)^{-1}|
\\
&\qquad
+
|\delta(M_1) - \delta(M_2)|.
\end{align*}
Here $\reach(M_i)$ and Hausdorff distance $HD(M_1,M_2)$ are 
for $M_1$ and $M_2$ as subsets of $E$.

\begin{theorem}
\label{separable-theorem}
The space $\Mm_\Gamma$ is a separable metric space.
\end{theorem}

\begin{proof}
The map 
$(M,g) 
\mapsto 
(M,g,\reach(M)^{-1},\delta(M))$
embeds $\Mm_\Gamma$ homeomorphically 
into the product of the Hausdorff metric space of nonempty compact subsets of $E$, the $C^q$ tensor space on $\tilde N$, and $\R^2$.  
This product is a separable metric space, so $\Mm_\Gamma$ is also separable.
\end{proof}

\begin{remark}\label{AI-remark}
An earlier draft of this paper had a somewhat more complicated
proof of Theorem~\ref{separable-theorem}.  I asked ChatGPT to proofread that draft, and it suggested substituting the proof given here.
\end{remark}

We define a map
\begin{align*}
&\pi: \Mm_\Gamma\to\tGg, \\
&\pi(M,g)=g.
\end{align*}

\begin{theorem}
\label{properness-theorem}
If $K$ is a closed, bounded subset
of $\Mm_\Gamma$, then $\pi:K\to \tGg$
is proper.
\end{theorem}

\begin{proof}
Suppose $(M_i,g_i)$ is a bounded sequence in $K$ such that $g_i$ converges in $C^q$ to a limit metric $g$.  Then there is a $c<\infty$ such that
\[
 \sup_i(\delta(M_i) + (\reach(M_i))^{-1}) \le c.
\]
Hence the $M_i$ all lie in a compact subset of
$\tN\setminus \partial \tN$.
By the Compactness Theorem~\ref{compactness-theorem} (with $k=q$ and with any $\alpha\in (0,1)$),
the $M_i$ converge (after passing to a subsequence) in $C^q$ to a limit surface $M$.
By Corollary~\ref{reach-corollary}, $\reach(M_i)$
converges to $\reach(M)$.
It follows easily that 
\[
 d((M_i,g_i), (M,g)) \to 0.
\]
Since $K$ is closed, $(M,g)\in K$.
\end{proof}

\begin{definition}
A {\bf $G$-manifold} is a differentiable manifold $M$ together with an action of $G$ on $M$, i.e., a homomorphism $\phi$ from $G$ to the group of diffeomorphisms of $M$.  We say that the $G$-manifold $(M,\phi)$ is smooth, $C^k$, or $C^{k,\alpha}$ if both $M$ and the diffeomorphisms in $\phi(G)$ are smooth, $C^k$, or $C^{k,\alpha}$.
\end{definition}

We say that two $G$-manifolds $(M_1,\phi_1)$ and $(M_2,\phi_2)$
are $G$-diffeomorphic if there is
an equivariant diffeomorphism, i.e.,
a diffeomorphism $F: M_1\to M_2$
such that
\[
   F \circ \phi_1(h) = \phi_2(h)\circ F
\]
for all $h\in G$.

Note that if $M$ is a $G$-invariant
submanifold of $\tN$, then 
the action of $G$ on $\tN$
gives a $G$-manifold structure to $M$.

\begin{lemma}
\label{G-diffeomorphic-lemma}
Suppose that the sequence $(M_i,g_i)\in \Mm_\Gamma$ converges to $(M,g)\in \Mm_\Gamma$.
Then $M_i$ and $M$ are $G$-diffeomorphic for all sufficiently large $i$.
\end{lemma}

\begin{proof}
For large~$i$, write $M_i$
as a normal graph over $M$.
\end{proof}

\begin{theorem}
\label{metrics-manifold-theorem}
The space $\Mm_\Gamma$ has the structure of
a $C^{q-2}$ Banach manifold, and 
\begin{align*}
&\pi: \Mm_\Gamma \to \tGg, \\
&\pi(M,g)=g
\end{align*}
is a $C^{q-2}$ Fredholm map of index $0$.
Furthermore,
\begin{enumerate}
\item 
\label{nullspace-item}
The nullspace of $D\pi$ at $(M,g)$
is naturally isomorphic to the space of $G$-equivariant normal Jacobi fields to $(M,g)$ that vanish at the boundary.
\begin{comment}
\item
\label{chart-item}
For each $(M_0,g_0)\in \Mm_\Gamma$, there there is a $G$-invariant neighborhood $W$ of $(M_0,g_0)$,
a $G$-invariant, $C^{q+1}$-embedded 
submanifold $\Sigma$ of $N$ with 
\marginpar{$\tN$}
\marginpar{$\tN$}
$\partial \Sigma=\partial M_0$, and a $C^{q-2}$ map
\[
  \Phi: W \to c^{2,\alpha}_G(\Sigma,N)
\]
such that for each $(M,g)\in W$, $\Phi(M,g)$ is a $G$-equivariant diffeomorphism from $\Sigma$ onto $M$ such that that $\Phi(M,g)|\partial \Sigma$ is the identity map.
\end{comment}
\item 
\label{degree-item}
If $U$ is a connected open subset of $\tGg$,
if $W$ is an open subset
 of $\Mm_\Gamma$,
and if $\pi:W\to U$ is proper, then there exists an integer~$d$ with the following property.  
If $g\in U$ is a regular value
of $\pi:W\to U$, then
\[
  d =
  \sum_{(M,g)\in W\cap \pi^{-1}(g)}
  (-1)^{G\mh\Index(M,g)}.
\]
\end{enumerate}
\end{theorem}

\begin{proof}
We can assume that $\Gamma$ is smooth. Otherwise, let $F:\tN\to \tN$
be a $C^{q+1}$, $G$-equivariant diffeomorphism
such that $\Gamma':=F(\Gamma)$ is smooth. Note that
\[
\Mm_{\Gamma'}=\{(F(M),(F^{-1})^\#g): (M,g)\in \Mm_\Gamma\}.
\]
Consequently 
the theorem holds for $\Mm_\Gamma$ if and only if it holds for $\Mm_{\Gamma'}$.

Let $(M_0,g_0)$ be an element of $\Mm_\Gamma$. We wish to construct a coordinate chart for a neighborhood of $(M_0,g_0)$ in $\Mm_\Gamma$.

Note that there exist smooth, $G$-invariant submanifolds of $\tN$ with boundary $\Gamma$ arbitrarily close in $C^2$ (or even in $C^q$)
to $M_0$.
Thus we can choose such a submanifold $\Sigma$ so that
$M_0$ is the graph over $\Sigma$ of a section of the normal bundle with $C^2$ norm $<\eps$, where $\eps$ is the injectivity radius of the normal bundle of $\Sigma$ in $\tN$.

Then for all $(M,g)\in \Mm_\Gamma$ sufficiently close to $(M_0,g_0)$, $M$ can be uniquely written as
the graph over $\Sigma$ of a section of the normal bundle with $C^2$ norm $<\eps$.
By uniqueness, the section is $G$-equivariant.

The proof of the manifold structure  near  $(M_0,g_0)$
and the proof of assertion~\eqref{nullspace-item}
are the same as the proof of~\cite{white-space-2}*{Theorem~2.1},  except that one replaces ``vector field'' by ``$G$-equivariant vector field'', ``nullity'' by ``$G$-nullity'', and so on.  
The proof of assertion~\eqref{degree-item} is exactly the same as the proof 
of~\cite{white-space-2}*{Theorem~5.1}.
\end{proof}

\begin{remark}
In~\cite{white-space-2},
the diffeomorphism type of the submanifolds in $\Mm$ is specified, whereas in 
Theorem~\ref{metrics-manifold-theorem}, it is not.  However, this does not affect the proofs, since they are local in $\Mm$.
Also, the theorems
 in~\cite{white-space-2} are stated for submanifolds without boundary, but the proofs work equally well for 
submanifolds with nonempty boundary that is smooth and fixed.
\end{remark}

\begin{corollary}
\label{bumpy-corollary}
Let $\tGbump$ be the set of $g\in \tGg$ such that each surface
in $\pi^{-1}(g)$ has $G$-nullity equal to~$0$.
Then $\tGbump$ is generic (i.e., comeager) in $\tGg$.
\end{corollary}

\begin{proof}
By Theorem~\ref{metrics-manifold-theorem}, $\tGg\setminus \tGbump$
is the set of critical values of $\pi$.  Thus the corollary follows
from the Sard-Smale Theorem.
\end{proof}

\begin{comment}
The Banach manifold structure in Theorem~\ref{metrics-theorem}
is proved by constructing charts.
The following theorem (which is not used in this paper) describes those charts:

\begin{theorem}
\label{chart-theorem}
For each $(M_0,g_0)\in \Mm_\Gamma$, there is a $G$-invariant neighborhood $W$ of $(M_0,g_0)$,
a $G$-invariant, $C^{q+1}$-embedded 
submanifold $\Sigma$ of $N$ with 
\marginpar{$\tN$}
\marginpar{$\tN$}
$\partial \Sigma=\partial M_0$, and a $C^{q-2}$ map
\[
  \Phi: W \to c^{2,\alpha}_G(\Sigma,N)
\]
such that for each $(M,g)\in W$, $\Phi(M,g)$ is a $G$-equivariant diffeomorphism from $\Sigma$ onto $M$ such that  $\Phi(M,g)|\partial \Sigma$ is the identity map.
\end{theorem}
\end{comment}

\begin{definition}
\label{Pp-definition}
Let $\Pp_\Gamma$ be the set of pairs
$(I,K$) such that $I$ is a path-connected subset of $\tGg$,
$K$ is a relatively open subset of $\pi^{-1}(I)\subset \Mm_\Gamma$, and 
\[
  \pi\vert_K: K \to I
\]
is proper.  
\end{definition}

\begin{theorem}
\label{Cq-metrics-theorem}
If $(I,K)\in \Pp_\Gamma$
and if $I$ is compact, then
there is a pair $(U,W)\in \Pp_\Gamma$ such that
\begin{enumerate}
\item $U$ is an open subset of $\tGg$ containing $I$.
\item  $W$ is a bounded open subset of $\Mm_\Gamma$ 
containing $K$.
\item
\label{agree-assertion}
$W\cap \pi^{-1}(I) = K$.
\end{enumerate}
Furthermore, there is an integer $d$ such that if $g\in U$
and if each surface in $W\cap \pi^{-1}(g)$ has $G$-nullity $0$, then
\begin{equation}
\label{d-day}
 d = \sum_{M\in W_g}
       (-1)^{G\mh\Index(M,g)},
       \tag{*}
\end{equation}
where $W_g=\{M: (M,g)\in W\cap\pi^{-1}(g)\}$.
\end{theorem}

\begin{proof}
Except for the last sentence, this is a special case of Theorem~\ref{metric-space-theorem}. (The properness hypothesis holds by
Theorem~\ref{properness-theorem}.)
The last sentence follows from Theorem~\ref{metrics-manifold-theorem}\eqref{degree-item}.
\end{proof}

\begin{corollary}
\label{Cq-metrics-corollary}
If $(I,K)\in \Pp_\Gamma$
and if $I$ is compact, then
there is an integer $d$ with the following property.  
If $g\in I$ and if each surface in $K\cap \pi^{-1}(g)$ has $G$-nullity $0$, then 
\[
  d = \sum_{M\in K_g}
      (-1)^{G\mh\Index(M,g)},
\]
where $K_g=\{M: (M,g)\in K\cap \pi^{-1}(g)\}$.
\end{corollary}

\begin{proof}
The corollary follows immediately from Assertion~\eqref{agree-assertion} and equation~\eqref{d-day} in Theorem~\ref{Cq-metrics-theorem}.
\end{proof}

\begin{theorem}
\label{disjoint-pairs-theorem}
Suppose $q$ is an integer $\ge 4$.
Suppose $(I,K_i)\in \Pp_\Gamma$ for $i=1,2$, 
$I$ is compact, and $K_1$ and $K_2$ are disjoint nonempty closed sets.
Then there exist an open subset $U$ of $\tGg$ and bounded open subsets $W_1, W_2$ of $\Mm_\Gamma$ such that
\begin{enumerate}
\item $I\subset U$.
\item $(U,W_1)$, $(U,W_2)$, and $(U,W_1\cup W_2)$ are in $\Pp_\Gamma$.
\item $K_i=W_i\cap \pi^{-1}(I)$
  for $i=1,2$.
\item $W_1$ and $W_2$ are disjoint.
\end{enumerate}
\end{theorem}

\begin{proof}
This follows from 
 Theorems~\ref{disjoint-metric-space-theorem} and
 \ref{properness-theorem}.
\end{proof}

\section{Triples}

\begin{definition}
For $g\in \Gg$ and $\Gamma\in \Bb$,
let $\Mm(g,\Gamma)$ be the set of $m$-dimensional, compact, smoothly embedded, $G$-invariant, $g$-minimal submanifolds of $N$ with boundary $\Gamma$.  We give $\Mm(g,\Gamma)$ the topology of smooth, multiplicity-one convergence.
Let $\Tt$ be the space of triples $(g,\Gamma, K)$
such that $g\in \Gg$, $\Gamma\in \Bb$, and
$K$ is a subset of
$\Mm(g,\Gamma)$ that is compact and relatively open in $\Mm(g,\Gamma)$.

We say that $(g,\Gamma, K)\in \Tt$ is {\bf nondegenerate} if each $M\in K$ has $G$-nullity $0$ (with respect to $g$).
\end{definition}

Note that if $(g,\Gamma, K)$
is nondegenerate, then $K$ is a finite set of surfaces.

\begin{definition}
\label{good-path-definition}
A {\bf good path} in $\Tt$ is a map
\[
  t\in [a,b] \mapsto (g(t), \Gamma(t),K(t)),
\]
such that
\begin{enumerate}
\item 
$t\mapsto g(t)$ is a continuous path in $\Gg$.
\item
$t\mapsto \Gamma(t)$ is a continuous path in $\Bb$.
\item
 $K(t)\subset \Mm(g(t),\Gamma(t))$ for each $t\in [a,b]$.
\item The set
\[
 \Kk:= \{ (t, M):  t\in [a,b], \, M\in K(t)\}
\]
is compact.
\item $\Kk$ is a relatively open subset of 
\[
  \Ss:=\{ (t, M): 
  t\in [a,b],\, 
  M\in \Mm(g(t),\Gamma(t))\}.
\]
\end{enumerate}
\end{definition}

Here, the topology on $\Gg$ is given by smooth convergence on compact subsets of $N$, and the topology
on submanifolds is given by smooth, multiplicity-one convergence.

Note that if $t\in I\mapsto (g(t),\Gamma(t), K(t))$ is a good path in $\Tt$, then 
\[
  (g(t), \Gamma(t), K(t))\in \Tt
\]
for each $t\in I$.

\begin{theorem}
\label{triples-theorem}
There is a unique map
\begin{equation*}
  \deg: \Tt \to \Zz
\end{equation*}
with the following properties:
\begin{enumerate}
\item 
\label{triples-formula}
If $(g,\Gamma,K)\in \Tt$
is nondegenerate, then 
\[
  \deg(g, \Gamma, K)
  =
  \sum_{M\in K}(-1)^{G\mh\Index(M,g)},
\]
\item If $t\in I\mapsto (g(t), \Gamma(t), K(t))$ 
is a good path in $\Tt$, then 
$\deg(g(t), \Gamma(t), K(t))$ 
is constant (i.e., independent of~$t$).
\end{enumerate}
\end{theorem}

Theorem~\ref{triples-theorem} is an immediate consequence of 
Theorems~\ref{triples-theorem-A} and~\ref{triples-theorem-B} below.

\begin{theorem}
\label{triples-theorem-A}
If $(g, \Gamma, K)\in \Tt$,
then there is a good path
\[
  t\in [0,1]\mapsto 
  (g(t), \Gamma, K(t))
\]
in $\Tt$
such that $(g(0), \Gamma, K(0))=(g,\Gamma,K)$
and such that $(g(1), \Gamma, K(1))$
is nondegenerate.
\end{theorem}

\begin{proof}
If $K =\varnothing$, the constant path has the asserted properties.
Thus we may assume that $K$ is nonempty.
Note that $\cup_{M\in K}M$ is compact.
Choose an $R$ so that 
$\partial B(0,R)$ is transverse to $N$, and large enough that
\[
  \cup_{M\in K}M \subset B(0,R).
\]
Let $\tN=N\cap \overline{B(0,R)}$,
let $q$ be an integer $\ge 4$,
let $\Mm_\Gamma$ and $\tGg$ be as in Section~\ref{fixed-b-section},
and let $\Pp_\Gamma$ be as in Definition~\ref{Pp-definition}.
Let $g_0$ be the restriction of $g$ to $\tN$, and let
 $K_0=\{(M,g_0): M\in K\}$.
Then 
\[
  (\{g_0\}, K_0) \in \Pp_\Gamma.
\]
Let $U\subset \tGg$ and $W\subset \Mm_\Gamma$
be the open sets given by 
Theorem~\ref{Cq-metrics-theorem}.
By replacing $U$ by a smaller $U'$
and $W$ by $W\cap \pi^{-1}(U')$, we can assume that $U$ is convex.

Let $\Cc$ be the set of
  $(M,h)\in W$ such 
  that $M$ has nonzero $G$-nullity with respect to the metric~$h$.
Let $\Ss=\pi(\Cc)$. 
Then $\Ss$ is a relatively closed subset of $U$ since $\Cc$ is closed in $W$ and $\pi:W\to U$ is proper.
By Corollary~\ref{bumpy-corollary}, $\Ss$ is also nowhere dense in $U$.  Thus there is a $C^\infty$ metric $g_1\in U\setminus \Ss$.

Now for $t\in [0,1]$, let
\[
  g(t)=(1-t)g_0 + t g_1,
\]
and let
\[
  K(t)= \{M: (M,g(t))\in W\}.
\]
Note that
\[
 Q:=\cup_{t\in[0,1]}\cup_{M\in K(t)} M
\]
is a compact subset of $B(0,R)$.
Hence
\[
   Q \subset B(0,\rho)
\]
for some $\rho<R$.

Let $f:E\to [0,1]$ be a smooth radial function
such that   
$f(p)=1$ for $|p|\le \rho$ and $f(p)=0$ for
$|p|\ge R$.  
For $t\in [0,1]$, define
a metric $g'(t)$ on $N$ by
\[
   g'(t) 
   = 
   \begin{cases}
   fg(t) + (1-f)g_0   
   \quad\text{on $\tN$, and}
   \\
   g \quad\text{on $N\setminus\tN$}.
   \end{cases}
\]
Recall that $g_0$ is the restriction of $g$ to $\tN$.
Thus $g'(t)$ is a smooth Riemannian metric on $N$
that agrees with $g(t)$ on $\overline{B(0,\rho)}$.
Consequently, each $M\in K(t)$ is $g'(t)$-minimal,
and its $G$-nullities with respect to $g(t)$
and to $g'(t)$ are equal.

It follows that 
\[
 t\in [0,1]\mapsto (g'(t),\Gamma,K(t))
\]
is a good path with the properties asserted
in Theorem~\ref{triples-theorem-A}.
\end{proof}

\begin{theorem}
\label{triples-theorem-Aplus}
In Theorem~\ref{triples-theorem-A},
suppose $K$ is the union
of two nonempty, disjoint compact sets $K_1$ and $K_2$.  Then we can choose
$(g(t),\Gamma,K(t))$ in such a way
that 
\begin{enumerate}
\item 
for each $t$, $K(t)$ is the union of two disjoint compact sets $K_1(t)$ and $K_2(t)$,
\item
$K_i(0)=K_i$ for $i=1,2$, and
\item 
$t\in [0,1]\mapsto (g(t),\Gamma,K_i(t))$ 
is a good path for $i=1,2$.
\end{enumerate}
\end{theorem}

\begin{proof}
Let $U$, $W_1$, and $W_2$ be the open sets given by Theorem~\ref{disjoint-pairs-theorem}.
As in the proof of 
Theorem~\ref{triples-theorem-A},
we may assume that $U$ is convex.
Now let $W=W_1\cup W_2$,
and define $g(t)$ and $K(t)$ (for
$t\in [0,1]$) as in that proof.
Then let 
\[
K_i(t)=\{M: (M,g(t))\in W_i\}
\]
for $i=1,2$.
\end{proof}

\begin{theorem}
\label{triples-theorem-B}
Suppose that 
$
t\in [0,1]\mapsto (g(t),\Gamma(t), K(t))
$
is 
a good path that is nondegenerate at $t=0$ and at $t=1$.  
Then
\[
\sum_{M\in K(0)}
(-1)^{G\mh\Index(M,g(0))}
=
\sum_{M\in K(1)}
(-1)^{G\mh\Index(M,g(1))}.
\]
\end{theorem}

\begin{proof}
Let $d_0$ and $d_1$ be integers.
Define a {\bf $(d_0,d_1)$-path} to be a good path $(g(t),\Gamma(t),K(t))$
that is nondegenerate for $t=0$ and $t=1$ and that satisfies
\[
\sum_{M\in K(t)}
(-1)^{G\mh\Index(M,g(t))}
=
\begin{cases}
d_0 &\text{if $t=0$, and} \\
d_1 &\text{if $t=1$.}
\end{cases}
\]
Suppose (for given $d_0$ and $d_1$)
that a $(d_0,d_1)$-path exists.
To prove the theorem, it suffices to show that $d_0=d_1$.

\begin{claim}
\label{ONE}
There is a $(d_0,d_1)$-path 
 $(g(t),\Gamma(t),K(t))$  in which the boundary $\Gamma(t)$ is constant: $\Gamma(t)\equiv \Gamma$.
\end{claim}

\begin{proof}[Proof of Claim~\ref{ONE}]
Let $(g(t),\Gamma(t),K(t))$ be
a $(d_0,d_1)$-path.

Local normal-graph charts lift the path $t\in [0,1]\mapsto \Gamma(t)$ to a
continuous family of smooth, $G$-equivariant embeddings of $\Gamma(0)$, starting at the inclusion.

By the Isotopy Extension Theorem (cf.~\cite{stewart2025}*{Lemma~2.33}), there is a continuous, $1$-parameter
family $F_t$ of $G$-equivariant, smooth diffeomorphisms of $N$
such that
\begin{enumerate}
\item $F_0$ is the identity map.
\item $F_t(\Gamma(0))=\Gamma(t)$.
\end{enumerate}
(To be more precise, $t\mapsto F_t$ is a continuous map
from $[0,1]$ to the space of smooth $G$-equivariant diffeomorphisms of $N$, where the topology of the space of diffeomorphisms is the topology of $C^\infty$ convergence on compact sets.)

Let $\Gamma=\Gamma(0)$.
Let $\tilde g(t)$ be the pull-back of $g(t)$ by $F_t$.
Let 
\[
 \tilde K(t) = \{F_t^{-1}(M): M\in K(t) \}.
\]
Then $t\in [0,1]\mapsto (\tilde g(t), \Gamma, \tilde K(t))$ is a 
 $(d_0,d_1)$-path in which the boundary $\Gamma$ is fixed.
Thus we have proved Claim~\ref{ONE}.
\end{proof}

\begin{claim}
\label{TWO}
After adjoining a disjoint compact $G$-manifold to $N$, 
there is a $(d_0,d_1)$-path 
$(g(t),\Gamma, K(t))$ in which
the boundary $\Gamma$ is fixed
and in which the map 
\[
 t\mapsto g(t)| (N\cap B(0,1))
\]
is one-to-one.  
\end{claim}

\begin{proof}[Proof of Claim~\ref{TWO}]
By Claim~\ref{ONE}, there is a $(d_0,d_1)$-path $(g(t),\Gamma,K(t))$
in which the boundary $\Gamma$ is fixed.

Let $n=\dim N$. Let $N'$ be a compact, $G$-invariant, smoothly embedded, $n$-dimensional 
submanifold of $B(0,1)\setminus N$.
(For example, recalling that $\dim N< \dim E$, let $p\in B(0,1)\setminus N$ be a point with trivial stabilizer, let $S$ be a very small $n$-sphere  centered at $p$, and let $N'$ be the union of $S$ and its images under $G$.)
Now replace the ambient space $N$ by $N\cup N'$.  Extend the metric $g(t)$ from $N$ to $N\cup N'$ by letting $g(t)$ on $N'$ be $e^t$ times the metric on $N'$ induced from the Euclidean metric on $E$.
Then the resulting $(g(t),\Gamma, K(t))$ is a $(d_0,d_1)$-path
with the asserted properties.
\end{proof}

Now let $(g(t),\Gamma, K(t))$
be a $(d_0,d_1)$-path with the properties specified in Claim~2.
Let $C$ be the union of the surfaces in $K(t)$, $t\in [0,1]$.
Then $C$ is compact. Choose $R>1$ so that $\partial B(0,R)$ is transverse to $N$ and so that  $C$ is contained in $B(0,R)$.  For $t\in [0,1]$,
let $g'(t)$ be the restriction
of $g(t)$ to $\tN:=N\cap \overline{B(0,R)}$.
Let
\[  
   I = \{g'(t): t\in [0,1]\},
\]
and let
\[
  K' = \{(M,g'(t)): t\in [0,1],\, M\in K(t)\}.
\]
Then $(I,K')\in \Pp_\Gamma$
(see Definition~\ref{Pp-definition}) and $I$ is compact,
so $d_0 = d_1$ by 
 Corollary~\ref{Cq-metrics-corollary}.
\end{proof}

\section{Additivity of the Degree}

\begin{theorem}
\label{additive-triples-theorem}
Suppose that $(g,\Gamma,K)\in \Tt$
and that $K$ is the union of two disjoint, closed subsets $K_1$ and $K_2$.
Then $(g,\Gamma,K_i)\in \Tt$
and
\[
\deg(g,\Gamma,K)
=
\deg(g,\Gamma,K_1)
+
\deg(g,\Gamma,K_2).
\]
\end{theorem}

\begin{proof}
Each $K_i$ is closed and open in $K$, hence compact and
relatively open in $\Mm(g,\Gamma)$, 
so $(g,\Gamma,K_i)\in \Tt$.
Since $\deg(g,\Gamma,\varnothing)=0$
by Theorem~\ref{triples-theorem}\eqref{triples-formula}, we can assume that both $K_1$ and $K_2$ are nonempty.

By Theorem~\ref{triples-theorem-Aplus},
there are good paths
$(g(t),\Gamma, K(t))$
and $(g(t),\Gamma, K_i(t))$ ($i=1,2$)
such that 
\begin{enumerate}
\item
$K(t)$ is the disjoint
union of $K_1(t)$ and $K_2(t)$ for each $t\in [0,1]$,
\item
$g(0)=g$, $K(0)=K$, and $K_i(0)=K_i$ 
for $i=1,2$.
\item 
$(g(1),\Gamma,K(1))$ is nondegenerate.
\end{enumerate}
Thus
\begin{align*}
\deg(g,\Gamma,K)
&=
\deg(g(1),\Gamma,K(1))
\\
&=
\sum_{M\in K(1)}
(-1)^{G\mh\Index(M,g(1))}
\\
&=
\sum_{M\in K_1(1)}
(-1)^{G\mh\Index(M,g(1))}
+
\sum_{M\in K_2(1)}
(-1)^{G\mh\Index(M,g(1))}
\\
&=
\deg(g(1),\Gamma,K_1(1))
+
\deg(g(1),\Gamma,K_2(1))
\\
&=
\deg(g,\Gamma,K_1)
+
\deg(g,\Gamma,K_2).
\end{align*}
\end{proof}

\section{Fixed Metrics}

Throughout this section, we assume that $\Sigma$ is a smooth, compact, $m$-dimensional manifold-with-boundary such that each component of $\Sigma$ has nonempty boundary,
and we fix a metric $g\in \Gg$.
Let $\Mm_g$ be the set of all $G$-invariant, $g$-minimal embedded submanifolds $M$ 
of $N$ such that $M$ is diffeomorphic to $\Sigma$
and such that $\partial M$ is smooth.
If $K\subset \Mm_g$ and 
 $S\subset  \Bb$, we let
\[
  K(S):=\{M\in K:  \partial M\in S\}.
\]
If $S\subset \Bb$ consists of a single element $\Gamma$, we will
sometimes write $\Gamma$ in place  of $\{\Gamma\}$ and $K(\Gamma)$
in place of $K(\{\Gamma\})$.

We define a metric $d(\cdot,\cdot)$ on $\Mm_g$ by
\begin{align*}
d(M_1,M_2)
&=
d_\Bb(\partial M_1,\partial M_2)
+
HD(M_1,M_2)
\\
&\qquad + |\reach(M_1)^{-1} - \reach(M_2)^{-1}|
\end{align*}
where $HD(\cdot,\cdot)$ is the Hausdorff distance between compact subsets of $E$.
(The sets we are interested in are subsets of $N$ and therefore of $E$.)

\begin{lemma}
\label{closed-bounded-lemma}
If $K$ is a closed, bounded subset of $\Mm_g$, then 
\[
  M\mapsto \partial M
\]
is a proper map from $K$ to $\Bb$.
\end{lemma}

This follows immediately from the Compactness Theorem~\ref{compactness-theorem}.
(Boundedness of $K$ implies that all the surfaces in $K$ lie in a compact subset of $N$ and that their reaches are bounded away from $0$.)

\begin{definition}
For $g\in \Gg$, let
\[
  \Ff_g = \Ff_g^G
\]
be the set of all pairs $(C,K)$
such that 
\begin{enumerate}
\item $C$ is a nonempty, path-connected subset of $\Bb$.
\item $K$ is a relatively open subset of $\Mm_g(C)$.
\item The map $M\mapsto \partial M$ is a proper map from $K$
to $C$.
\end{enumerate}
\end{definition}

\begin{theorem}
\label{main-boundary-theorem}
There is a unique map
\[
  \deg_g: \Ff_g\to \Zz
\]
with the following properties.
If $(C,K)\in \Ff_g$ and $\Gamma\in C$, then
\begin{enumerate}
\item
\label{point-property}
$\deg_g(C,K)=\deg_g(\Gamma, K(\Gamma))$.
\item 
\label{formula-property}
If each surface in $K(\Gamma)$ has $G$-nullity $0$, then
\[
\deg_g(C,K)
=
\sum_{M\in K(\Gamma)}
(-1)^{G\mh\Index(M,g)}.
\]
\item
\label{nothing-property}
If $K(\Gamma)=\varnothing$,
then $\deg_g(C,K)=0$.
\item 
\label{additive-property}
If $K$ is the disjoint union of compact sets $K_1$ and $K_2$, then
\[
\deg_g(C,K)
=
\deg_g(C,K_1)
+
\deg_g(C,K_2).
\]
\end{enumerate}
Furthermore,
 if $(\Gamma, K)\in \Ff_g$, then
$
  (g,\Gamma,K)\in \Tt
$
and 
\[
  \deg_g(\Gamma, K)
  =
  \deg(g,\Gamma,K).
\]
\end{theorem}

To prove Theorem~\ref{main-boundary-theorem}, 
it is convenient first to prove existence, then uniqueness.

\begin{theorem}
There exists a map $\deg_g: \Ff_g\to \Zz$ having the properties listed in Theorem~\ref{main-boundary-theorem}.
\end{theorem}

\begin{proof}
Suppose $(C,K)\in \Ff_g$.
Note that for each $\Gamma\in C$,
\[
  (g, \Gamma, K(\Gamma)) \in \Tt,
\]
so, by Theorem~\ref{triples-theorem}, it has a degree.
We would like to define
\begin{equation}
\label{candidate}
\deg_g(C,K):=\deg(g,\Gamma,K(\Gamma))
\end{equation}
for $\Gamma\in C$.
For that to make sense, we must show:

\begin{claim*}
$\deg(g,\Gamma,K(\Gamma))$ does not depend on the choice 
of $\Gamma\in C$.
\end{claim*}

To prove the claim,
suppose $\Gamma_0$ and $\Gamma_1$ are in $C$. Since $C$ is 
 path-connected, there is a path
\[
 t\in [0,1]\mapsto \Gamma(t) 
\]
in $C$
with $\Gamma(0)=\Gamma_0$
and $\Gamma(1)=\Gamma_1$.
Let 
\[
  K(t)
  =
  K(\Gamma(t)).
\]
Since $(C,K)\in \Ff_g$, one
readily checks that
$t\in [0,1]
\mapsto (g, \Gamma(t), K(t))$
is a good path.
By Theorem~\ref{triples-theorem},
the degree is constant along
this good path.
In particular,
\[
 \deg(g,\Gamma_0,K(\Gamma_0))
 =
 \deg(g,\Gamma_1,K(\Gamma_1)).
\]
Thus~\eqref{candidate}
is independent of the choice of
 $\Gamma$,
 so~\eqref{candidate}
does define a map
from $\Ff_g$ to $\Zz$.

By its definition and by Theorem~\ref{triples-theorem},
$\deg_g:\Ff_g\to \Zz$ has Properties~\eqref{point-property} and~\eqref{formula-property}
in Theorem~\ref{main-boundary-theorem}.
Property~\eqref{nothing-property} is a special case of Property~\eqref{formula-property}.

To prove Property~\eqref{additive-property}, let $\Gamma\in C$.
By Theorem~\ref{additive-triples-theorem}
and Property~\eqref{point-property},
\begin{align*}
\deg_g(C,K)
&=
\deg_g(\Gamma,K(\Gamma))
\\
&=
\deg(g,\Gamma,K(\Gamma))
\\
&=
\deg(g,\Gamma,K_1(\Gamma))
+
\deg(g,\Gamma,K_2(\Gamma))
\\
&=
\deg_g(\Gamma,K_1(\Gamma))
+
\deg_g(\Gamma,K_2(\Gamma))
\\
&=
\deg_g(C,K_1) + \deg_g(C,K_2).
\end{align*}
Thus $\deg_g:\Ff_g\to \Zz$ has Properties~\eqref{point-property}--\eqref{additive-property} in Theorem~\ref{main-boundary-theorem}.
\end{proof}

\begin{lemma}
\label{expansion-lemma}
Suppose $(\Gamma,K)\in \Ff_g$,
where $\Gamma\in \Bb$.
Then there are open sets $U$ in $\Bb$ and $W$ in $\Mm_g$ such that 
\begin{enumerate}
\item $\Gamma\in U$,
\item $K\subset W$,
\item $W(\Gamma)=K$, and
\item $(U,W)\in \Ff_g$.
\end{enumerate}
\end{lemma}

\begin{proof}
This follows from Theorem~\ref{metric-space-theorem} (together with 
Lemma~\ref{closed-bounded-lemma}) applied to the metric spaces $X=\Mm_g$, $Y=\Bb$, and the map $\pi:M\mapsto \partial M$. (Local path-connectedness of $\Bb$ is easily proved using
local normal-graph charts.)
\end{proof}

\begin{proposition}
There is only one map
\[
 \deg_g: \Ff_g \to \Zz
\]
having Properties~\eqref{point-property} 
 and~\eqref{formula-property}
 in Theorem~\ref{main-boundary-theorem}.
\end{proposition}

\begin{proof}
Let $(C_1,K_1)\in \Ff_g$ and let $\Gamma\in C_1$. 
Let $K=K_1(\Gamma)$.
Then $(\Gamma, K)\in \Ff_g$.
Let $U$ and $W$ be as in Lemma~\ref{expansion-lemma}.

By Theorem~\ref{wiggly-theorem}, for generic $\Gamma'$ in $\Bb$, every surface in $\Mm_g(\Gamma')$ has $G$-nullity~$0$.  In particular, there is such a $\Gamma'$ in $U$.
By Properties~\eqref{point-property}
and~\eqref{formula-property} 
in
Theorem~\ref{main-boundary-theorem},
\begin{align*}
\deg_g(C_1,K_1)
&=
\deg_g(\Gamma, K_1(\Gamma))
\\
&=
\deg_g(U,W)
\\
&=
\sum_{M\in W(\Gamma')}
 (-1)^{G\mh\Index(M,g)}.
\end{align*}
Hence the value of $\deg_g(C_1,K_1)$ is determined by Properties~\eqref{point-property}
and~\eqref{formula-property}.
\end{proof}

\begin{comment}
\begin{theorem}
Suppose 
\[
 t\in [0,1]\mapsto g(t)\in \Gg
\]
and
\[
 t\in [0,1]\mapsto K(t)\subset \Mm(g(t),\Gamma(t)).
\]
Suppose that the set
\[
\Kk:=\{(t,M): t\in [0,1],\, M\in K(t)\}
\]
is a compact, relatively open
subset of 
\[
   \{(t,M):t\in [0,1], \,
     M\in \Mm_g(\Gamma)\}.
\]
\end{comment}

\section{Generic Nondegeneracy for Varying Boundaries}

\newcommand{\bdry}{\widetilde\partial}

Now suppose $\Sigma$ is a compact $G$-manifold, each component of which has nonempty boundary.
Two $G$-equivariant maps $f$ and $g$ from $\Sigma$ to $E$  are called {\bf equivalent} 
if there is a $G$-equivariant $C^1$ diffeomorphism $u:\Sigma\to \Sigma$ such that $f=g\circ u$ and $u(p)=p$ for all $p\in\partial \Sigma$.  We let $[f]$
denote the equivalence class of $f$.
If $[f]$ is an equivalence class of maps from $\Sigma$ to $E$, we let
\[
  \bdry[f] :=  f|\partial \Sigma.
\]

For an integer $k\ge 2$ and for $0<\alpha<1$, we let  $\Ee=\Ee^{k,\alpha}$ be
the space of $G$-equivariant, $c^{k,\alpha}$ embeddings of $\partial\Sigma$ 
into $N$.  We let $\Ee^\infty$ be the space of smooth, $G$-equivariant embeddings of $\partial\Sigma$ into $N$.

\begin{definition}
We let $\Mm^{k,\alpha}=\Mm^{k,\alpha}(\Sigma)$ be the space
of all equivalence classes of $G$-equivariant, minimal, $c^{k,\alpha}$ embeddings of $\Sigma$ into $N$.
We let $\Mm^\infty$ be the set
of all equivalence classes of $G$-equivariant, minimal, $C^\infty$ embeddings of $\Sigma$ into $N$.
\end{definition}

(By definition, an element of $\Mm^{k,\alpha}$
is the equivalence class of a $c^{k,\alpha}$ map, but that equivalence class will also contain reparametrizations
that are only $C^1$.)

Note that
\begin{gather*}
\Mm^\infty\subset \Mm^{j,\alpha}
\subset \Mm^{k,\alpha},
\\
\Ee^\infty \subset \Ee^{j,\alpha}
\subset \Ee^{k,\alpha}
\end{gather*}
if $j\ge k$.

\begin{definition}
\label{controlling-sets}
If $n$ is a positive integer and if $\omega=(k,\alpha)$ or if $\omega=\infty$, we let
 $\Cc_n^\omega$ be the set of all $M\in \Mm^\omega$ such that 
\begin{equation}
\label{casual}
\begin{gathered}
M\subset \overline{B(0,n)},
\\
\reach(M)\ge 1/n,
\tag{*}
\end{gathered}
\end{equation}
and $M$ has nonzero $G$-nullity.  
\end{definition}

(Strictly speaking, $M$ is an equivalence class of maps, not a set, so we should replace~$M$ in~\eqref{casual}
by $f(\Sigma)$, where $M=[f]$.)

Let
\[
   \Ss_n^\omega=\{\bdry M: M\in \Cc_n^\omega\}.
\]

Note that if $\omega<\omega'$, then
\begin{align*}
\Cc_n^{\omega'} &= \Cc_n^\omega\cap \Mm^{\omega'}, \\
\Ss_n^{\omega'} &= \Ss_n^\omega\cap \Ee^{\omega'}.
\end{align*}
(The ordering of $\omega$'s is given by
$j< (j,\alpha)<(j,\beta)<j+1<\infty$ for $0<\alpha<\beta<1$.)

\begin{theorem}
\label{thesis-theorem}
Suppose that $\partial \Sigma$ is nonempty. 
The space $\Mm^{k,\alpha}$ is a smooth Banach manifold, and  
\begin{equation*}
  \bdry: \Mm^{k,\alpha}\to \Ee^{k,\alpha}
\end{equation*}
is a smooth map of Fredholm index $0$.
For each $M\in \Mm^{k,\alpha}$, the 
dimension of the kernel of $D\tilde\partial$ at $M$
is equal to the $G$-nullity of $M$.
\end{theorem}

\begin{proof}
The proof is the same as the proof
of Theorem~3.3 in~\cite{white-space-1}. (One replaces ``vector field'' by ``$G$-equivariant vector field'', and so on.)
\end{proof}

\begin{corollary}
\label{cnd-corollary}
The set
$
  \Ss_n^{k,\alpha}
$
is a closed, nowhere dense subset of $\Ee^{k,\alpha}$.
\end{corollary}

\begin{proof}
The map
\[
  \bdry: \Cc^{k,\alpha}_n\to \Ee^{k,\alpha}
\]
is proper
by the Compactness Theorem~\ref{compactness-theorem}.
Thus its image $\Ss_n^{k,\alpha}$ is a closed
subset of $\Ee^{k,\alpha}$.

By Theorem~\ref{thesis-theorem}, each surface in $\Cc_n^{k,\alpha}$
is a critical point of $\bdry:\Mm^{k,\alpha}\to \Ee^{k,\alpha}$.
Thus $\Ss_n^{k,\alpha}$ is nowhere dense by the Sard-Smale Theorem.
\end{proof}

\begin{corollary}
\label{infinity-cnd-corollary}
The set $\Ss_n^\infty$
is closed and nowhere dense in $\Ee^\infty$.
\end{corollary}

\begin{proof}
Note that 
 $\Ss_n^\infty
= 
 \Ss^{k,\alpha}_n
 \cap
 \Ee^\infty$.
By
Corollary~\ref{cnd-corollary}, and because
the inclusion
$\Ee^\infty\subset \Ee^{k,\alpha}$
is continuous,
 $\Ss_n^\infty$ 
 is closed
 in $\Ee^\infty$.

Let $f\in \Ee^\infty$, and let $U$ be an open subset of $\Ee^\infty$ containing $f$.
Then there is an integer $k\ge 2$
and an $\eps>0$ such that the set
\[
  U':=\{f'\in \Ee^\infty: \|f'-f\|_{C^k}<\eps\}
\]
is contained in $U$.

Now let 
\[
  U''= \{f'\in \Ee^{k,\alpha}: 
         \|f'-f\|_{C^k} < \eps\}.
\]
By Corollary~\ref{cnd-corollary}, $U''\setminus \Ss_n^{k,\alpha}$ is a nonempty open subset of $\Ee^{k,\alpha}$.
Thus it contains a smooth $G$-equivariant 
embedding~$f'$. Therefore, $f'\in U$.
Since $S_n^\infty\subset S_n^{k,\alpha}$, $f'\in U\setminus S_n^\infty$.
\end{proof}

\begin{lemma}
\label{almost-there-lemma}
Let $\widehat\Ee$
be the set of smooth embedded submanifolds of $N$ that are $G$-diffeomorphic to $\partial \Sigma$.
Let $\widehat\Ss$ be the set of $\Gamma\in \widehat\Ee$ such that
$\Gamma$ bounds a minimal submanifold that is $G$-diffeomorphic to $\Sigma$ and that 
has nonzero $G$-nullity.
Then $\widehat\Ss$ is a meager subset of $\widehat\Ee$.
\end{lemma}

\begin{proof}
Let
\[
  \Ss^\infty=\cup_n\Ss^\infty_n.
\]
By Corollary~\ref{infinity-cnd-corollary}, $\Ss^\infty$
is a meager subset of $\Ee^\infty$.
Define a surjective map $\Pi:\Ee^\infty\to \widehat\Ee$ by 
\[
\Pi(f) = f(\partial \Sigma).
\]
Note that 
\begin{equation}
\label{quotient}
\widehat\Ss=\Pi(\Ss^\infty).
\end{equation}

\begin{claim}
\label{open-mapping-claim}
The map $\Pi: \Ee^\infty\to\widehat\Ee$
is an open mapping.
\end{claim}

Claim~\ref{open-mapping-claim} follows from the fact that if $\Gamma'\in \widehat\Ee$ is sufficiently close to $\Gamma\in \widehat\Ee$,
then $\Gamma'$ can be written a normal graph over $\Gamma$.

\begin{claim} 
\label{relatively-open-claim}
Suppose $\Gamma\in \widehat\Ss$.
 Then $\Ss^\infty\cap \Pi^{-1}(\Gamma)$
 is a nonempty, relatively open subset of 
 $\Pi^{-1}(\Gamma)$.
\end{claim}

\begin{proof}[Proof of claim]
The set $\Ss^\infty\cap \Pi^{-1}(\Gamma)$ is nonempty by~\eqref{quotient}. Thus there is 
an $f\in \Ss^\infty\cap \Pi^{-1}(\Gamma)$.

Let $\Dd$ be the group of $G$-equivariant, smooth diffeomorphisms of $\partial \Sigma$.
Let $\Dd_0$ be the connected component of $\Dd$ containing the identity map.  Note that $\Dd_0$ is an open subset of $\Dd$.
Note also that
\[
   u\in \Dd \mapsto f\circ u
\]
is a homeomorphism from $\Dd$
to $\Pi^{-1}(\Gamma)$.
Furthermore, if $f'\in \Ss^\infty$,
then $f'\circ w\in \Ss^\infty$
for all $w\in \Dd_0$.
(Precomposition by $w\in \Dd_0$ preserves~$\Ss^\infty$ because an equivariant isotopy from the identity to
$w$ extends across an equivariant collar of $\partial \Sigma$.
Precomposing the spanning embedding with this
extension realizes the new boundary parametrization with the same minimal image and $G$-nullity.)
Since $\Dd_0$ is an open subset of $\Dd$, $\Ss^\infty\cap\Pi^{-1}(\Gamma)$ is a relatively open subset of $\Pi^{-1}(\Gamma)$.
\end{proof}

Lemma~\ref{almost-there-lemma} follows immediately from
Claims~\ref{open-mapping-claim} and~\ref{relatively-open-claim} and the following extension of the Kuratowski-Ulam Theorem:

\begin{theorem}
\label{KU-theorem}
Suppose that $X$ is an open subset of a complete, separable metric space, that $Y$ is a Hausdorff space, and that $f:X\to Y$ is a continuous, open map, and that $S$ is a meager subset of $X$. 
Let $Q$ be the set of $y\in Y$ such that $S\cap f^{-1}(y)$ is not a meager
subset of $f^{-1}(y)$.
Then $Q$ is a meager subset of $Y$. 
In particular, if $Q'$ is the set of $y\in Y$ such that
$S\cap f^{-1}(y)$ contains a nonempty relatively open subset of $f^{-1}(y)$, then $Q'$ is a meager subset of $Y$.
\end{theorem}

Except for the last assertion, Theorem~\ref{KU-theorem} is a special case of Theorem~7.6(iii) of~\cite{chen}.
The last assertion holds for the following reason. 
If $y\in Y$, then $(\overline{X}\setminus X)\cup f^{-1}(y)$ is a complete separable metric space, and $f^{-1}(y)$ is an open subset of it, so $f^{-1}(y)$ is a Baire space.
Hence $Q'\subset Q$.
\end{proof}

\begin{theorem}
\label{wiggly-theorem}
Let $\widetilde\Ee$ be the set
of compact, closed, smooth, $G$-invariant submanifolds of $N$.
Let $\widetilde\Ss$ be the set of $\Gamma\in \widetilde\Ee$ such that
$\Gamma$ bounds a compact, $G$-invariant, minimal submanifold of $N$ that has nonzero $G$-nullity
and that has no closed components.
Then $\widetilde\Ss$ is 
a meager subset of $\widetilde\Ee$.
\end{theorem}

\begin{proof}
Theorem~\ref{wiggly-theorem} follows from Lemma~\ref{almost-there-lemma} and the fact that there are only countably many $G$-diffeomorphism classes of compact, smooth $G$-manifolds-with-boundary.
\end{proof}

\begin{theorem}
\label{R-thesis-theorem}
Suppose that $R$ is a closed $G$-invariant region in $N$ with smooth boundary.
Let $\Ee^{k,\alpha}_R$ be the set
of $\gamma\in \Ee^{k,\alpha}$
such that $\gamma(\partial\Sigma)\subset \partial R$.
Let $\Mm^{k,\alpha}_R$ be the set of $M\in \Mm^{k,\alpha}$ such that
\begin{enumerate}
\item $\bdry M \in \Ee^{k,\alpha}_R$.
\item $M\subset R$ and $M\cap \partial R=\partial M$. 
\item 
For each $p\in \partial M$,
$
  \Tan(M,p)\not\subset \Tan(\partial R,p)
$.
\end{enumerate}
Then $\Mm^{k,\alpha}_R$ is a smooth Banach manifold, and 
\[
   \bdry: \Mm^{k,\alpha}_R
   \to
   \Ee^{k,\alpha}_R
\]
is a smooth Fredholm map of index~$0$.
For each $M\in \Mm^{k,\alpha}_R$, the 
dimension of the kernel of $D\tilde\partial$ at $M$
is equal to the $G$-nullity of $M$.
\end{theorem}

The proof of Theorem~\ref{R-thesis-theorem} is the same as the proof
of Theorem~\ref{thesis-theorem}.
See the discussion in \S8 of~\cite{white-space-1}.

\begin{theorem}
\label{R-wiggly-theorem}
Let $R$ be a closed, $G$-invariant region in $N$ with smooth boundary.  
Let $\widetilde\Ee_R$ be the set of compact, closed, smooth, $G$-invariant submanifolds of $\partial R$.
Let $\widetilde\Ss_R$ be the set of 
$\Gamma\in \widetilde\Ee_R$ such that $\Gamma$ bounds a compact, smooth, $G$-invariant minimal submanifold~$M$ of $R$ with the following properties:
\begin{enumerate}
\item $M\cap \partial R=\partial M$.
\item For each $p\in \partial M$, $\Tan(M,p)
\not\subset
\Tan(\partial R,p)$.
\item $M$ has nonzero $G$-nullity.
\item $M$ has no closed components.
\end{enumerate}
Then $\widetilde\Ss_R$
is a meager subset 
of $\widetilde\Ee_R$.
\end{theorem}

Theorem~\ref{R-wiggly-theorem}
follows from Theorem~\ref{R-thesis-theorem}
in the same way
that Theorem~\ref{wiggly-theorem}
follows from
Theorem~\ref{thesis-theorem}, except that one replaces 
Definition~\ref{controlling-sets} by the following
definition.

\begin{definition}
Let $\Mm^\infty_R$
 denote the smooth version of the space in Theorem~\ref{R-thesis-theorem}. 
For $\omega=(k,\alpha)$ or  $\omega=\infty$ and
for each positive 
integer~$n$, let
 $\Cc_n^\omega$ be the set of all $M\in \Mm^\omega_R$ such that 
\begin{enumerate}
\item $M \subset\overline{B(0,n)}$.
\item $\reach(M)\ge 1/n$.
\item 
$\dist(p,\partial R)
\ge
(1/n)\dist(p,\partial M)$ 
for every $p\in M$.
\item 
$M$ has nonzero $G$-nullity. 
\end{enumerate}
\end{definition}

\end{document}